\documentclass[oneside,reqno]{amsart}

\usepackage{geometry}
\usepackage{mathtools}
\usepackage{amsmath}
\usepackage{amsthm}
\usepackage{amssymb}
\usepackage{tikz}
\usepackage{tikz-cd}
\usepackage[all,cmtip]{xy}
\usepackage{float}
\usepackage{indentfirst}
\usepackage[mathscr]{euscript}
\usepackage{stmaryrd}
\usepackage{hyperref}
\usepackage{csquotes}

\makeatletter
\def\blfootnote{\gdef\@thefnmark{}\@footnotetext}
\makeatother

\theoremstyle{plain}
\newtheorem{thm}{Theorem}[section]
\newtheorem{prop}[thm]{Proposition}
\newtheorem{lem}[thm]{Lemma}
\newtheorem{cor}[thm]{Corollary}

\theoremstyle{definition}

\newtheorem{exa}[thm]{Example}
\newtheorem*{ack}{Acknowledgements}

\theoremstyle{remark}
\newtheorem{rmk}[thm]{Remark}

\numberwithin{equation}{section}

\title[Homotopy invariance and splitting of conormal bundles]{Homotopy invariance and splitting of conormal bundles in wrapped Fukaya categories}

\author{Jongmyeong Kim}
\address{Center for Geometry and Physics, Institute for Basic Science (IBS), Pohang 37673, Republic of Korea}
\email{thereisnoroyalroadtogeometry@gmail.com}

\begin{document}

\begin{abstract}
	We study the conormal bundles as objects of the wrapped Fukaya categories of the cotangent bundles.
	We prove that homotopic embeddings of a closed smooth manifold have quasi-isomorphic conormal bundles after matching their brane structures.
	We also prove splitting criteria providing sufficient conditions under which a conormal bundle splits into shifted copies of a cotangent fiber.
	We provide some examples of conormal bundles which are quasi-isomorphic but not exact cylindrical Lagrangian isotopic.
	We also see that a splitting of a conormal bundle depends on the choice of a coefficient field.
\end{abstract}

\maketitle


\section{Introduction}

\subsection{Questions}

Let $Q$ be a connected closed smooth manifold.
A closed smooth submanifold $N \subset Q$ determines an exact cylindrical Lagrangian submanifold $\nu^*N \subset T^*Q$ called the {\em conormal bundle} of $N$.
Equipping it with a brane structure, it can be considered as an object of the {\em wrapped Fukaya category} $\mathcal{W}(T^*Q;\mathbf{k})$.
It is therefore natural to ask which features of the embedding are reflected in this object.
In this paper, we study its dependence on the homotopy class of the embedding and give sufficient conditions under which it splits into shifted copies of a cotangent fiber.

A starting point is the following observation by Abouzaid and Diogo.
With the conventions of this paper, their result can be stated as follows.

\begin{prop}[{\cite[Proposition 4.6]{abo-dio23}}]\label{prop-ad}
	Let $i : S^1 \hookrightarrow S^3$ be a smooth embedding.
	Then there is a quasi-isomorphism
	\begin{equation}\label{eq-ad}
		\nu^*i(S^1) \simeq T^*_xS^3 \oplus T^*_xS^3[-1]
	\end{equation}
	in $\mathrm{Tw}\,\mathcal{W}(T^*S^3;\mathbf{k})$ for suitably chosen brane structures.
\end{prop}

The conormal bundle on the left hand side of \eqref{eq-ad} is connected as a submanifold whereas the right hand side is the direct sum of two nonzero objects.
This example shows that the connectedness of a Lagrangian submanifold does not imply the indecomposability of the corresponding object.

This example leads to two questions:
\begin{enumerate}
	\item Do homotopic embeddings determine quasi-isomorphic conormal bundles after matching their brane structures?
	\item Under what conditions does a conormal bundle split into shifted copies of a cotangent fiber and how are the multiplicities determined?
\end{enumerate}

The first question concerns homotopies of maps whose intermediate maps need not be embeddings.
It is stronger than the invariance under isotopies of embeddings which follows immediately by taking the cotangent lifts.
The second question is sensitive to the choice of a brane structure.
Over a coefficient field of characteristic different from two, changing a relative Pin$^+$ structure can change the number of summands (see Section \ref{sec6}).

\subsection{Results}

Throughout the paper, the wrapped Fukaya category $\mathcal{W}(T^*Q) = \mathcal{W}_b(T^*Q)$ has the background class $b=\pi^*w_2(Q) \in H^2(T^*Q;\mathbf{Z}_2)$ and is defined over a coefficient field $\mathbf{k}$.
In particular, any conormal bundle can be regarded as an object of $\mathcal{W}(T^*Q)$.

Our first result answers the homotopy invariance question.

\begin{thm}[Homotopy invariance]\label{thm-hom-inv}
	Let $Q,N$ be connected closed smooth manifolds and $i_0,i_1 : N \hookrightarrow Q$ be smooth embeddings.
	If $i_0$ and $i_1$ are homotopic, then there is a quasi-isomorphism
	\begin{equation*}
		\nu^*i_0(N) \simeq \nu^*i_1(N)
	\end{equation*}
	in $\mathrm{Tw}\,\mathcal{W}(T^*Q;\mathbf{k})$ for suitably chosen brane structures.
\end{thm}

\begin{rmk}
	Since we assumed that there is merely a homotopy between $i_0$ and $i_1$ as smooth maps, a brane structure (i.e., a grading and a relative Pin$^+$ structure) on $\nu^*i_0(N)$ cannot in general be transported to that on $\nu^*i_1(N)$ using the homotopy.
	Theorem \ref{thm-hom-inv} states that, for a given brane structure on $\nu^*i_0(N)$, there is a brane structure on $\nu^*i_1(N)$ which makes them quasi-isomorphic in $\mathrm{Tw}\,\mathcal{W}(T^*Q;\mathbf{k})$.
	However the proof of Theorem \ref{thm-hom-inv} implicitly shows how to transport a given brane structure on $\nu^*i_0(N)$ to $\nu^*i_1(N)$.
	
	The same interpretation applies to the other statements in this paper of this type.
\end{rmk}

The multiplicities in our splitting theorems are given by the twisted Betti numbers.
For a rank-one integral local system $\mathcal{L}$ on $N$, set $\mathcal{L}_\mathbf{k} = \mathcal{L} \otimes_\mathbf{Z} \mathbf{k}$ and $b_j(N;\mathcal{L}_\mathbf{k}) = \dim H^j(N;\mathcal{L}_\mathbf{k})$.
We will see in Section \ref{sec5} how to determine a rank-one integral local system $\mathcal{L}$ on $N$ from the ordered pair $(Z_Q,\nu^*N)$ of cleanly intersecting exact Lagrangian branes.
Note that, if $\mathrm{char}\,\mathbf{k} = 2$, then $\mathcal{L}_\mathbf{k}$ becomes trivial and thus we have $b_j(N;\mathcal{L}_\mathbf{k}) = b_j(N;\mathbf{Z}_2)$.

The first splitting criterion assumes a gap in the homology of the based loop space $\Omega_qQ$.
Its proof is an immediate generalization of that of \cite[Proposition 4.6]{abo-dio23}.

\begin{thm}[Loop homology gap implies splitting]\label{thm-loop-splt}
	Let $Q$ be a simply-connected closed smooth manifold such that
	\begin{equation}\label{eq-loop-gap}
		H_j(\Omega_qQ;\mathbf{k})=0 \quad (0<j<m)
	\end{equation}
	for an integer $m \geq 1$.
	Let $N^d \subset Q$ be a connected closed smooth manifold with $d \leq m$ and fix a relative spin structure on $\nu^*N$.
	Then there is a quasi-isomorphism
	\begin{equation*}
		\nu^*N \simeq \bigoplus_{j=0}^d T^*_qQ[-j]^{\oplus b_j(N;\mathcal{L}_\mathbf{k})}
	\end{equation*}
	in $\mathrm{Tw}\,\mathcal{W}(T^*Q;\mathbf{k})$ for a suitably chosen grading structure.
\end{thm}

In particular, we obtain the following generalization of Proposition \ref{prop-ad}.

\begin{cor}\label{cor-sph-splt}
	Let $N^d \subset S^m$ be a connected closed smooth submanifold with $d<m$ and fix a spin structure on $\nu^*N$.
	Then there is a quasi-isomorphism
	\begin{equation*}
		\nu^*N \simeq \bigoplus_{j=0}^d T^*_xS^m[-j]^{\oplus b_j(N;\mathcal{L}_\mathbf{k})}
	\end{equation*}
	in $\mathrm{Tw}\,\mathcal{W}(T^*S^m;\mathbf{k})$ for a suitably chosen grading structure.
\end{cor}

\begin{proof}
	For $m=1$, it is trivial.
	For $m \geq 2$, the based loop space $\Omega_xS^m$ is $(m-2)$-connected and hence $H_j(\Omega_qS^m;\mathbf{k})=0$ for all $0<j<m-1$.
	Applying Theorem \ref{thm-loop-splt}, we obtain the assertion.
\end{proof}

The second splitting criterion removes both the simply-connectedness and loop homology gap assumptions.
Instead we replace them by a condition on the embedding itself.

\begin{thm}[Null-homotopy implies splitting]\label{thm-nul-splt}
	Let $Q,N^d$ be connected closed smooth manifolds and $i : N \hookrightarrow Q$ be a smooth embedding.
	Fix a relative Pin$^+$ structure on $\nu^*i(N)$.
	If $i$ is null-homotopic, then there is a quasi-isomorphism
	\begin{equation*}
		\nu^*i(N) \simeq \bigoplus_{j=0}^d T^*_qQ[-j]^{\oplus b_j(N;\mathcal{L}_\mathbf{k})}
	\end{equation*}
	in $\mathrm{Tw}\,\mathcal{W}(T^*Q;\mathbf{k})$ for a suitably chosen grading structure.
\end{thm}

\subsection{Examples}

In Section \ref{sec6}, we will see some exotic examples.
We construct two pairs of null-homotopic embeddings whose conormal bundles are quasi-isomorphic after matching brane structures but are not cylindrical Lagrangian isotopic.
The examples also make explicit the dependence of the splitting on the spin structure and the characteristic of the coefficient field.

The first example consists of a local unknot and a local trefoil knot in the 3-torus $T^3$.
Both embeddings are null-homotopic and therefore their conormal bundles are quasi-isomorphic as objects of the wrapped Fukaya category by Theorem \ref{thm-hom-inv}.
We will see however that, although both of them are diffeomorphic to $S^1 \times \mathbf{R}^2$, they cannot be connected by an isotopy of cylindrical Lagrangian submanifolds.

Denote by $L \in \mathcal{W}(T^*T^3)$ the object determined by either conormal bundle.
We will see how its splitting depends on two spin structures $\mathfrak{s}_+,\mathfrak{s}_-$ on $L$.
If $\mathrm{char}\,\mathbf{k} \neq 2$, we have
\begin{equation*}
	(L,\mathfrak{s}_u) \simeq
	\begin{cases}
		F \oplus F[-1] & (u=+),\\
		0 & (u=-)
	\end{cases}
\end{equation*}
where $F=T^*_xT^3$.
If $\mathrm{char}\,\mathbf{k} = 2$, both spin structures give $L \simeq F \oplus F[-1]$.

The second example consists of two embeddings of Klein bottles into the 4-sphere $S^4$.
Both embeddings are null-homotopic and therefore their conormal bundles are quasi-isomorphic as objects of the wrapped Fukaya category by Theorem \ref{thm-hom-inv}.
We will see however that they are not even diffeomorphic although both of them are homotopy equivalent to the Klein bottle.

Denote by $L \in \mathcal{W}(T^*S^4)$ the object determined by either conormal bundle.
We will see how its splitting depend on four spin structures $\mathfrak{s}_{++},\mathfrak{s}_{-+},\mathfrak{s}_{+-},\mathfrak{s}_{--}$ on $L$.
If $\mathrm{char}\,\mathbf{k} \neq 2$, we have
\begin{equation*}
	(L,\mathfrak{s}_{uv}) \simeq
	\begin{cases}
		F \oplus F[-1] & (uv=++),\\
		F[-1] \oplus F[-2] & (uv=-+),\\
		0 & (uv=+- \text{ or } --)
	\end{cases}
\end{equation*}
where $F=T^*_xS^4$.
If $\mathrm{char}\,\mathbf{k} = 2$, all of them give $L \simeq F \oplus F[-1]^{\oplus 2} \oplus F[-2]$.

\begin{ack}
The author thanks Do\u{g}ancan Karaba\c{s} and Tatsuki Kuwagaki for valuable comments on this work.
Section \ref{sec6} was written based on examples generated by GPT-6 Astra.
This work was supported by the Institute for Basic Science (IBS-R003-D1).
\end{ack}

\section{Preliminaries}

\subsection{Cotangent bundles and conormal bundles}

Let $Q$ be a connected closed smooth manifold.
The {\em cotangent bundle} of $Q$ is defined by
\begin{equation*}
	T^*Q = \{ (q,p) \,|\, q \in Q,p \in T^*_qQ \}.
\end{equation*}
It admits a canonical Liouville 1-form $\lambda$ given by $\lambda_{(q,p)}(v) = p(d\pi(v))$ where $\pi : T^*Q \to Q$ denotes the projection.

A closed smooth submanifold $N \subset Q$ determines an exact cylindrical Lagrangian submanifold
\begin{equation*}
	\nu^*N = \{ (q,p) \in T^*Q \,|\, q \in N,p|_{T_qN}=0 \}
\end{equation*}
called the {\em conormal bundle} of $N$.
It is a vector bundle over $N$ and thus deformation retracts onto $N$.
In particular, it is connected whenever $N$ is connected.

Two standard examples of exact Lagrangian submanifolds of $T^*Q$ can be described as conormal bundles.

\begin{exa}
	(1) The conormal bundle of the entire manifold $Q$ is the {\em zero section}
	\begin{equation*}
		Z_Q = \{ (q,0) \,|\, q \in Q \}.
	\end{equation*}
	(2) The conormal bundle of a point $q \in Q$ is the {\em cotangent fiber} $T_q^*Q$ at $q$.
\end{exa}

\subsection{Wrapped Fukaya categories}

Let $X$ be a Liouville manifold and fix a background class $b \in H^2(X;\mathbf{Z}_2)$.
Assume that $2c_1(X)=0 \in H^2(X;\mathbf{Z})$.
Associated to them is an $A_\infty$-category $\mathcal{W}(X;\mathbf{k}) = \mathcal{W}_b(X;\mathbf{k})$ called the {\em wrapped Fukaya category} of $X$ (see \cite{abo-sei10}).

Throughout the paper, we adopt a version which is $\mathbf{Z}$-graded and linear over a field $\mathbf{k}$.
In particular, the objects of $\mathcal{W}(X;\mathbf{k})$ are exact cylindrical Lagrangian submanifolds of $X$ equipped with a grading structure in the sense of \cite{sei00} and a relative Pin$^+$ structure with respect to the background class $b$.
Such an exact Lagrangian submanifold $L$ is called an {\em exact Lagrangian brane} and the pair consisting of its grading and relative Pin$^+$ structures is called a {\em brane structure} on $L$.
The morphism space between $L_0,L_1 \in \mathcal{W}(X;\mathbf{k})$ is given by the {\em wrapped Floer cochain complex} $CW^*(L_0,L_1;\mathbf{k})$ which is a $\mathbf{Z}$-graded cochain complex of vector spaces over $\mathbf{k}$.

We also assume that $\mathcal{W}(X;\mathbf{k})$ is strictly unital.
This can be achieved either by passing to a strictly unital model of a cohomologically unital one or by using the construction of \cite{gps20}.

In this paper, we consider $X = T^*Q$ with the background class $b = \pi^*w_2(Q) \in H^2(T^*Q;\mathbf{Z}_2)$.
It is known that every conormal bundle $\nu^*N$ can be equipped with a grading and a relative Pin$^+$-structure (see \cite[Propositions 5.3.4 and 5.3.6]{nad-zas09}).
Thus it can always be treated as an object of $\mathcal{W}(T^*Q;\mathbf{k})$.

Moreover we assume that brane structures on the zero section $Z_Q$ and a cotangent fiber $T^*_qQ$ are arranged so that their wrapped Floer cohomology is concentrated in degree 0, i.e.,
\begin{equation*}
	HW^*(Z_Q,T^*_qQ;\mathbf{k}) \cong \mathbf{k}.
\end{equation*}

\begin{rmk}
	In general, the first and second Stiefel--Whitney classes of the conormal bundle $L = \nu^*N$ are given by
	\begin{equation*}
		w_1(L) = \pi^*w_1(Q)|_L,\quad w_2(L) = \pi^*w_2(Q)|_L.
	\end{equation*}
	Therefore $L$ admits an orientation (resp. a spin structure, a Pin$^+$ structure) whenever $Q$ does.
\end{rmk}

\begin{rmk}[{\cite[Remark 2.30]{gps24b}}]\label{rmk-ham-inv}
	Any isotopy of exact cylindrical Lagrangian submanifolds induces a quasi-isomorphism in the wrapped Fukaya category with brane structures transported along the isotopy.
	In this paper, we will apply this fact to exact Hamiltonian isotopies which are cylindrical at infinity.
\end{rmk}

\subsection{Twisted complexes}

Let us quickly review twisted complexes in an $A_\infty$-category.
We refer the reader to \cite{sei08} for details.

Let $\mathcal{A}$ be an $A_\infty$-category.
A {\em (one-sided) twisted complex} in $\mathcal{A}$ is a pair
\begin{equation*}
	\left( \bigoplus_{j=1}^r X_j[s_j],\delta \right)
\end{equation*}
where $X_j \in \mathcal{A}$, $s_j \in \mathbf{Z}$ and $\delta = (\delta_{j,k}) \in \bigoplus_{j,k=1}^r \mathcal{A}^{1-s_j+s_k}(X_j,X_k)$ which is strictly lower triangular for some ordering of the summands and satisfies the {\em Maurer--Cartan equation}
\begin{equation*}
	\sum_{k \geq 1} \mu_\mathcal{A}^k(\delta,\dots,\delta) = 0.
\end{equation*}
Note that the strict lower triangularity makes this sum finite.
The morphism space between twisted complexes is given by the direct sum of the morphism spaces of their summands.
Its $A_\infty$-compositions are defined by inserting strings of the differentials of twisted complexes into the $A_\infty$-compositions of $\mathcal{A}$.
This way, twisted complexes form an $A_\infty$-category $\mathrm{Tw}\,\mathcal{A}$.

An $A_\infty$-functor $\mathcal{F} : \mathcal{A} \to \mathcal{B}$ extends to an $A_\infty$-functor $\mathrm{Tw}\,\mathcal{F} : \mathrm{Tw}\,\mathcal{A} \to \mathrm{Tw}\,\mathcal{B}$ between the $A_\infty$-categories of twisted complexes (see \cite[Section 3m]{sei08}).
Moreover, a cohomologically fully faithful $A_\infty$-functor remains cohomologically fully faithful after extending to twisted complexes (see \cite[Lemma 3.23]{sei08}).
Throughout the paper, we often identify an $A_\infty$-functor with its extension to twisted complexes without mentioning it explicitly.

\section{K\"unneth embedding and cancellation lemma}

\subsection{K\"unneth embedding}

Our proofs of the main theorems use a stabilization of a cotangent bundle.
That is to say, we will enlarge the cotangent bundle $T^*Q$ by taking the product with $T^*S^m$ for some $m \geq 2$.
Accordingly, we need an $A_\infty$-functor relating the wrapped Fukaya categories before and after taking a stabilization.

The {\em K\"unneth embedding} serves this purpose.
It can be thought of as an $A_\infty$-functorial realization of a quasi-isomorphism
\begin{equation*}
	CW^*(L_0,L_1;\mathbf{k}) \otimes CW^*(K_0,K_1;\mathbf{k}) \simeq CW^*(L_0 \times K_0,L_1 \times K_1;\mathbf{k}).
\end{equation*}

\begin{thm}[K\"unneth embedding {\cite[Theorem 1.5]{gps24b}}]\label{thm-kunneth}
	For Liouville manifolds $X,Y$, there is a cohomologically fully faithful $A_\infty$-bifunctor
	\begin{equation*}
		\mathcal{K} : \mathcal{W}(X;\mathbf{k}) \otimes \mathcal{W}(Y;\mathbf{k}) \to \mathcal{W}(X \times Y;\mathbf{k})
	\end{equation*}
	sending $(L \subset X,K \subset Y)$ to a cylindrization of their product $L \times K \subset X \times Y$.
	Moreover, if $\lambda_X|_L = \lambda_Y|_K = 0$, then $L \times K$ is already cylindrical.
\end{thm}

The conormal bundle $L = \nu^*N$ satisfies $\lambda|_L=0$.
Therefore the $A_\infty$-bifunctor $\mathcal{K}$ sends a pair $(\nu^*N,\nu^*M)$ of conormal bundles to their genuine product $\nu^*N \times \nu^*M = \nu^*(N \times M)$ which is again a conormal bundle.

\subsection{Cancellation lemma}

The strategy for proving the main theorems is first to stabilize $T^*Q$ to $T^*Q \times T^*S^m$ and then cancel the stabilization factor $T^*S^m$.
In particular, the conormal bundle $\nu^*N \subset T^*Q$ is sent to $\nu^*N \times T^*_xS^m \subset T^*Q \times T^*S^m$ under this stabilization.
The cancellation lemma will show that a quasi-isomorphism between stabilized Lagrangian submanifolds implies a quasi-isomorphism between unstabilized Lagrangian submanifolds.

Let us first prove the following lemma which can be regarded as a rephrasing of a K\"unneth-type quasi-isomorphism.

\begin{lem}\label{lem-qiso}
	Let $\mathcal{A},\mathcal{B},\mathcal{C}$ be strictly unital $A_\infty$-categories and
	\begin{equation*}
		\mathcal{K} : \mathcal{A} \otimes \mathcal{B} \to \mathcal{C}
	\end{equation*}
	be a cohomologically fully faithful $A_\infty$-bifunctor.
	Let $X \in \mathcal{A}$ and $Z,G \in \mathcal{B}$.
	Define an $A_\infty$-functor $\mathcal{K}_Z : \mathcal{A} \to \mathcal{C}$ by $\mathcal{K}_Z = \mathcal{K}(-,Z)$.
	Then there is a quasi-isomorphism
	\begin{equation*}
		\Phi : \mathcal{Y}_X \otimes \mathcal{B}(Z,G) \to \mathcal{K}_Z^*\mathcal{Y}_{\mathcal{K}(X,G)}
	\end{equation*}
	of right $\mathcal{A}$-modules where $\mathcal{Y}_X = \mathcal{A}(-,X)$ and $\mathcal{Y}_{\mathcal{K}(X,G)} = \mathcal{C}(-,\mathcal{K}(X,G))$ denote the right Yoneda modules.
\end{lem}

\begin{proof}
	Write $\mathcal{M} = \mathcal{K}_Z^*\mathcal{Y}_{\mathcal{K}(X,G)}$.
	Note that the first component of the $A_\infty$-functor $\mathcal{K}(X,-) : \mathcal{B} \to \mathcal{C}$ gives a chain map
	\begin{equation*}
		\alpha : \mathcal{B}(Z,G) \to \mathcal{C}(\mathcal{K}(X,Z),\mathcal{K}(X,G)) = \mathcal{M}(X).
	\end{equation*}
	On the other hand, the $A_\infty$-Yoneda lemma gives a quasi-isomorphism
	\begin{equation*}
		\lambda : \mathcal{M}(X) \to \mathrm{hom}_\mathcal{A}(\mathcal{Y}_X,\mathcal{M})
	\end{equation*}
	where $\mathrm{hom}_\mathcal{A}(-,-)$ denotes the morphism space of the category of right $\mathcal{A}$-modules.
	Composing these two chain maps, we obtain a chain map
	\begin{equation*}
		\lambda \circ \alpha : \mathcal{B}(Z,G) \to \mathrm{hom}_\mathcal{A}(\mathcal{Y}_X,\mathcal{M}).
	\end{equation*}
	
	Applying the tensor-Hom adjunction to $\lambda \circ \alpha$, we obtain a closed morphism
	\begin{equation*}
		\Phi : \mathcal{Y}_X \otimes \mathcal{B}(Z,G) \to \mathcal{M}
	\end{equation*}
	of right $\mathcal{A}$-modules.
	This is a quasi-isomorphism.
	Indeed, its first component
	\begin{equation*}
		\Phi^{1|0}_E : \mathcal{A}(E,X) \otimes \mathcal{B}(Z,G) \to \mathcal{C}(\mathcal{K}(E,Z),\mathcal{K}(X,G))
	\end{equation*}
	is given by
	\begin{align*}
		\Phi^{1|0}_E(f \otimes g)
		&= (-1)^{|f||g|} (\lambda(\alpha(g)))^{1|0}_E(f)\\
		&= (-1)^{|f||g|} \mu_\mathcal{M}^{1|1}(\alpha(g),f)\\
		&= (-1)^{|f||g|} \mu_{\mathcal{Y}_{\mathcal{K}(X,G)}}^{1|1}(\mathcal{K}^{0|1}_X(g),\mathcal{K}^{1|0}_Z(f))\\
		&= (-1)^{|f||g|} \mu_\mathcal{C}^2(\mathcal{K}^{0|1}_X(g),\mathcal{K}^{1|0}_Z(f))
	\end{align*}
	where $\mathcal{K}^{1|0}_Z : \mathcal{A}(E,X) \to \mathcal{C}(\mathcal{K}(E,Z),\mathcal{K}(X,Z))$ and $\mathcal{K}^{0|1}_X : \mathcal{B}(Z,G) \to \mathcal{C}(\mathcal{K}(X,Z),\mathcal{K}(X,G))$ denote the first components of the $A_\infty$-bifunctor $\mathcal{K} : \mathcal{A} \otimes \mathcal{B} \to \mathcal{C}$.
	Since $\mathcal{K}$ is cohomologically fully faithful, it gives an isomorphism between their cohomologies.
	This shows that $\Phi^{1|0}_E$ is a quasi-isomorphism for every $E \in \mathcal{A}$.
\end{proof}

It turns out the existence of $Z,G \in \mathcal{W}(T^*S^m;\mathbf{k})$ such that $CW^*(Z,G;\mathbf{k}) \simeq \mathbf{k}$ allows us to cancel the stabilization factor in $T^*Q \times T^*S^m$.
Indeed, we can take $Z = Z_{S^m}$ to be the zero section and $G = T^*_xS^m$ to be a cotangent fiber.

\begin{cor}[Cancellation lemma]\label{cor-cancel}
	Let $\mathcal{A},\mathcal{B},\mathcal{C}$ be strictly unital $A_\infty$-categories and
	\begin{equation*}
		\mathcal{K} : \mathcal{A} \otimes \mathcal{B} \to \mathcal{C}
	\end{equation*}
	be a cohomologically fully faithful $A_\infty$-bifunctor.
	Assume that there are objects $Z,G \in \mathcal{B}$ such that there is a quasi-isomorphism $\mathcal{B}(Z,G) \simeq \mathbf{k}[c]$ for some $c \in \mathbf{Z}$.
	Then, for $X,Y \in \mathcal{A}$, a quasi-isomorphism $\mathcal{K}(X,G) \simeq \mathcal{K}(Y,G)$ in $\mathcal{C}$ implies a quasi-isomorphism $X \simeq Y$ in $\mathcal{A}$.
\end{cor}

\begin{proof}
	By Lemma \ref{lem-qiso}, there is a quasi-isomorphism
	\begin{equation*}
		\Phi : \mathcal{Y}_X \otimes \mathcal{B}(Z,G) \to \mathcal{K}_Z^*\mathcal{Y}_{\mathcal{K}(X,G)}
	\end{equation*}
	Hence, using $\mathcal{B}(Z,G) \simeq \mathbf{k}[c]$, we obtain a quasi-isomorphism
	\begin{equation*}
		\mathcal{Y}_X[c] \simeq \mathcal{K}_Z^*\mathcal{Y}_{\mathcal{K}(X,G)}
	\end{equation*}
	of right $\mathcal{A}$-modules.
	Therefore the assumed quasi-isomorphism $\mathcal{K}(X,G) \simeq \mathcal{K}(Y,G)$ gives a quasi-isomorphism $\mathcal{Y}_X \simeq \mathcal{Y}_Y$ of right Yoneda modules.
	This shows that $X \simeq Y$ in $\mathcal{A}$ by the $A_\infty$-Yoneda lemma.
\end{proof}

\section{Stabilized isotopies and homotopy invariance}

\subsection{Stabilized isotopies}

Let $f_0,f_1 : X \to Y$ be smooth maps.
By a {\em smooth homotopy} from $f_0$ to $f_1$, we mean a smooth map $H : [0,1] \times X \to Y$ such that $H(j,x) = f_j(x)$ for $j=0,1$.
By abusing notation, we write $H_t(x) = H(t,x)$ and call $H_t : X \to Y$ a smooth homotopy.
Note that, even if $f_0,f_1$ are smooth embeddings, each intermediate $H_t$ is not required to be a smooth embedding.
On the other hand, a {\em smooth isotopy} $I_t : X \to Y$ of smooth embeddings requires each intermediate $I_t$ to be a smooth embedding.

The first step towards the proof of Theorem \ref{thm-hom-inv} is to upgrade a smooth homotopy to a smooth isotopy of smooth embeddings by introducing an additional coordinate.

\begin{lem}\label{lem-stab-iso}
	Let $Q$ be a smooth manifold and $N$ be a closed smooth manifold.
	Let $i_0,i_1 : N \hookrightarrow Q$ be smooth embeddings and $H_t : N \to Q$ be a smooth homotopy between them.
	Then there are an integer $m \geq 2$, a point $x \in S^m$, and a smooth isotopy $I_t : N \hookrightarrow Q \times S^m$ of smooth embeddings such that $I_j(q) = (i_j(q),x)$ for $j=0,1$.
\end{lem}

\begin{proof}
	Choose a smooth embedding $e : N \hookrightarrow \mathbf{R}^m$, for some $m \geq 2$, scaled into a ball $0 \in B \subset \mathbf{R}^m$.
	Also choose a smooth embedding $f : B \hookrightarrow S^m$ with $f(0) = x$.
	Let $\chi : [0,1] \to [0,1]$ be a smooth function such that $\chi(0)=\chi(1)=0$ and $\chi(t)>0$ for $0<t<1$.
	Then we define
	\begin{equation*}
		I_t(q) = (H_t(q),f(\chi(t)e(q))).
	\end{equation*}
	For $0<t<1$, it is a smooth embedding since the second component is.
	At $t=0,1$, it is a smooth embedding since the first component is.
	Therefore it is a smooth isotopy of smooth embeddings such that $I_j(q) = (i_j(q),x)$ for $j=0,1$.
\end{proof}

\subsection{Homotopy invariance}

After extending a smooth isotopy of smooth embeddings to an ambient isotopy, we can lift it to an exact Hamiltonian isotopy of the cotangent bundle.
It induces an exact Hamiltonian isotopy from a conormal bundle to another conormal bundle.

\begin{lem}\label{lem-cot-lift}
	Let $Q$ be a closed smooth manifold and $N \subset Q$ be a closed smooth submanifold.
	Let $\varphi_t : Q \to Q$ be a smooth isotopy and $N_t = \varphi_t(N)$.
	Then its cotangent lift gives an exact Hamiltonian isotopy from $\nu^*N_0$ to $\nu^*N_t$.
\end{lem}

\begin{proof}
	Recall that the cotangent lift is given by
	\begin{equation*}
		\widehat{\varphi}_t(q,p) = (\varphi_t(q),p \circ (d\varphi_t)_q^{-1}).
	\end{equation*}
	For each $t$, it is an exact symplectomorphism of $T^*Q$.
	It can be obtained as the Hamiltonian isotopy generated by the Hamiltonian $H_t(q,p)  = p(V_t(q))$ where $V_t = \dot{\varphi}_t \circ \varphi_t^{-1}$.
	Note that $p \in T_q^*Q$ annihilates $T_qN_0$ exactly when $p \circ (d\varphi_t)_q^{-1}$ annihilates $T_{\varphi_t(q)}N_t = d\varphi_t(T_qN_0)$.
	Therefore $\widehat{\varphi}_t$ is an exact Hamiltonian isotopy taking $\nu^*N_0$ to $\nu^*N_t$.
\end{proof}

\begin{proof}[Proof of Theorem \ref{thm-hom-inv}]
	Write $L_j = \nu^*i_j(N)$ for $j=0,1$.
	Applying Lemma \ref{lem-stab-iso}, we obtain a smooth isotopy $I_t : N \hookrightarrow Q \times S^m$ of smooth embeddings such that $I_j(q) = (i_j(q),x)$ for $j=0,1$.
	Since $N$ is compact, we can extend it to an ambient isotopy $\varphi_t : Q \times S^m \to Q \times S^m$.
	Then Lemma \ref{lem-cot-lift} shows that its cotangent lift $\widehat{\varphi}_t : T^*Q \times T^*S^m \to T^*Q \times T^*S^m$ is an exact Hamiltonian isotopy from $L_0 \times G$ to $L_1 \times G$ where $G = T_x^*S^m$.
	
	By Remark \ref{rmk-ham-inv}, we have $L_0 \times G \simeq L_1 \times G$ or, equivalently,
	\begin{equation*}
		\mathcal{K}(L_0,G) \simeq \mathcal{K}(L_1,G)
	\end{equation*}
	in $\mathrm{Tw}\,\mathcal{W}(T^*Q \times T^*S^m;\mathbf{k})$ for suitably chosen brane structures.
	We can now apply Corollary \ref{cor-cancel} for $Z = Z_{S^m}$, $G = T^*_xS^m$.
	This concludes that $L_0 \simeq L_1$ in $\mathrm{Tw}\,\mathcal{W}(T^*Q;\mathbf{k})$.
\end{proof}

\section{Splitting theorems}\label{sec5}

\subsection{Algebraic splitting lemma}

Let us first show an algebraic criterion which shows when a twisted complex consisting of shifted copies of a single object splits.
It turns out it splits if the range of those shifts is less than or equal to a certain gap in the endomorphism cohomology.

\begin{lem}[Algebraic splitting lemma]\label{lem-twi-splt}
	Let $\mathcal{A}$ be a strictly unital $A_\infty$-category.
	Suppose $F \in \mathcal{A}$ satisfies
	\begin{equation}\label{eq-van}
		H^0\mathcal{A}(F,F) \cong \mathbf{k},\quad H^j\mathcal{A}(F,F)=0 \quad (-w<j<0 \text{ or } 0<j<w+2)
	\end{equation}
	for an integer $w \geq 1$.
	Consider a twisted complex in $\mathcal{A}$ of the form
	\begin{equation*}
		L = \left( \bigoplus_{j=1}^r F[s_j],\delta \right)
	\end{equation*}
	such that
	\begin{equation}\label{eq-width}
		\max_j s_j - \min_j s_j \leq w.
	\end{equation}
	Then $L$ is quasi-isomorphic to a direct sum of shifted copies of $F$ in $\mathrm{Tw}\,\mathcal{A}$.
\end{lem}

\begin{proof}
	Passing to a strictly unital minimal model, we may assume that $\mathcal{A}$ is strictly unital and minimal.
	Then the assumption \eqref{eq-van} becomes
	\begin{equation}\label{eq-van'}
		\mathcal{A}^0(F,F) \cong \mathbf{k},\quad \mathcal{A}^j(F,F)=0 \quad (-w<j<0 \text{ or } 0<j<w+2).
	\end{equation}
	
	Each component of $\delta$ lies in $\mathcal{A}^1(F[s_j],F[s_k]) \cong \mathcal{A}^{1-s_j+s_k}(F,F)$.
	Since the assumption \eqref{eq-width} implies that $-w<1-s_j+s_k<w+2$, the assumption \eqref{eq-van'} forces such a component to be nonzero only in degree zero.
	Thus every component of $\delta$ is a scalar multiple of the strict unit $\mathrm{id}_F$.
	
	By the minimality and the strict unitality, all terms except those involving $\mu_\mathcal{A}^2$ in the Maurer--Cartan equation for $\delta$ vanish.
	This implies that there is a cochain complex
	\begin{equation*}
		V = \left( \bigoplus_{j=1}^r \mathbf{k}[s_j],D \right)
	\end{equation*}
	such that $L \simeq V \otimes F$.
	Note that the Maurer--Cartan equation for $\delta$ gives the Maurer--Cartan equation for $D$ which is precisely $D^2=0$.
	Since $V$ is quasi-isomorphic to its cohomology $H^*V$, we conclude that
	\begin{equation*}
		L \simeq H^*V \otimes F \simeq \bigoplus_{j \in \mathbf{Z}} F[-j]^{\oplus \dim H^jV}
	\end{equation*}
	in $\mathrm{Tw}\,\mathcal{A}$.
\end{proof}

\subsection{Loop homology gap implies splitting}

Interpreting Lemma \ref{lem-twi-splt} in terms of the wrapped Fukaya category, we obtain the following theorem.
The proof is essentially the same as that of \cite[Proposition 4.6]{abo-dio23}.

\begin{thm}\label{thm-gen-splt}
	Let $Q$ be a simply-connected closed smooth manifold such that
	\begin{equation}\label{eq-hw-van}
		HW^j(T^*_qQ,T^*_qQ;\mathbf{k})=0 \quad (-m<j<0)
	\end{equation}
	for an integer $m \geq 1$.
	If $L \in \mathcal{W}(T^*Q;\mathbf{k})$ admits a compactly supported Hamiltonian perturbation transverse to $Z_Q$ whose intersection degrees lie in an interval of width at most $m$, then there is a quasi-isomorphism
	\begin{equation}\label{eq-gen-splt}
		L \simeq \bigoplus_{j \in \mathbf{Z}} T^*_qQ[-j]^{\oplus \dim HW^j(Z_Q,L;\mathbf{k})}
	\end{equation}
	in $\mathrm{Tw}\,\mathcal{W}(T^*Q;\mathbf{k})$.
\end{thm}

\begin{proof}
	Suppose a compactly supported Hamiltonian perturbation of $L$ intersects transversely with $Z_Q$ at $q_1,\dots,q_r$.
	By \cite[Lemma 2.4]{abo12} (cf. \cite[Proof of Proposition 4.6]{abo-dio23}), there is a quasi-isomorphism
	\begin{equation*}
		L \simeq \left( \bigoplus_{j=1}^r T^*_qQ[-|q_j|],\delta \right)
	\end{equation*}
	in $\mathrm{Tw}\,\mathcal{W}(T^*Q;\mathbf{k})$ where $\delta$ is defined by counting the Floer strips between $Z_Q$ and $L$.
	
	On the other hand, the assumption \eqref{eq-hw-van} together with the fact that $HW^j(T^*_qQ,T^*_qQ;\mathbf{k}) \cong H_{-j}(\Omega_qQ;\mathbf{k})$ (see \cite[Theorem B]{abb-sch10}) gives
	\begin{equation*}
		HW^0(T^*_qQ,T^*_qQ;\mathbf{k}) \cong \mathbf{k},\quad HW^j(T^*_qQ,T^*_qQ;\mathbf{k})=0 \quad (-m<j<0 \text{ or } j>0).
	\end{equation*}
	Therefore the assumption \eqref{eq-van} of Lemma \ref{lem-twi-splt} is satisfied.
	Moreover the assumption that the intersection degrees $|q_1|,\dots,|q_r|$ lie in an interval of width at most $m$ implies that the assumption \eqref{eq-width} of Lemma \ref{lem-twi-splt} is also satisfied.
	
	Consequently, applying Lemma \ref{lem-twi-splt}, we see that
	\begin{equation*}
		L \simeq \bigoplus_{j \in \mathbf{Z}} T^*_qQ[-j]^{\oplus n_j}.
	\end{equation*}
	Then, applying $\dim HW^k(Z_Q,-;\mathbf{k})$, we obtain
	\begin{align*}
		\dim HW^k(Z_Q,L;\mathbf{k})
		&= \dim \bigoplus_{j \in \mathbf{Z}} HW^k(Z_Q,T^*_qQ[-j];\mathbf{k})^{\oplus n_j}\\
		&= \sum_{j \in \mathbf{Z}} n_j \cdot \dim HW^{k-j}(Z_Q,T^*_qQ;\mathbf{k})\\
		&= n_k
	\end{align*}
	where we used the convention that $HW^*(Z_Q,T^*_qQ;\mathbf{k}) \cong \mathbf{k}$.
	This shows that
	\begin{equation*}
		L \simeq \bigoplus_{j \in \mathbf{Z}} T^*_qQ[-j]^{\oplus \dim HW^j(Z_Q,L;\mathbf{k})}
	\end{equation*}
	in $\mathrm{Tw}\,\mathcal{W}(T^*Q;\mathbf{k})$.
\end{proof}

When $L=\nu^*N$, the numbers $\dim HW^j(Z_Q,L;\mathbf{k})$ of the summands $T^*_qQ[-j]$ in \eqref{eq-gen-splt} can be described using the twisted Betti numbers $b_j(N;\mathcal{L}_\mathbf{k})$ of $N$ with respect to a rank-one local system $\mathcal{L}_\mathbf{k}$ determined by a given relative Pin$^+$ structure on $\nu^*N$.
This can be obtained by a Floer--Morse comparison result, studied by \cite{poz94,sei99,sch16}, which compares the Floer cohomology of two cleanly intersecting Lagrangian submanifolds with the twisted Morse cohomology of their clean intersection.
In general, it is known that there is a spectral sequence whose first page consists of the twisted Morse cohomologies of connected components of the clean intersection which converges to the Floer cohomology.
However, since the clean intersection $Z_Q \cap \nu^*N \simeq N$ is assumed to be connected in our case, the spectral sequence degenerates at the first page and so those two cohomologies coincide.

Let us review a Floer--Morse comparison result in our case following an exposition by \cite{sei10}.
Let $Q$ be an oriented connected closed smooth manifold and $N \subset Q$ be a connected closed smooth submanifold.
Consider the zero section $Z_Q$ and the conormal bundle $\nu^*N$ which intersect cleanly along $C = Z_Q \cap \nu^*N \simeq N$.
Equip them with relative spin structures.
Then they determine a rank-one integral local system $\mathcal{L}$ on $N$ as follows.

Write $L_0 = Z_Q$ and $L_1 = \nu^*N$.
Let $\Lambda_i = TL_i|_C$ and $K = TC$.
Choose complements $N_i$ so that $\Lambda_i = K \oplus N_i$.
Then the symplectic form gives a nondegenerate pairing $\omega : N_0 \otimes N_1 \to \mathbf{R}$.
By choosing a metric $g$ on $N_0$, it gives an isomorphism $I : N_0 \to N_1$ given by $\omega(v,Iw) = -g(v,w)$.
Then we obtain a path of Lagrangian subbundles
\begin{equation}\label{eq-lag-path}
	\Lambda_t = K \oplus \{(1-t)v+tIv \,|\, v \in N_0\}
\end{equation}
from $\Lambda_0$ to $\Lambda_1$.

Now by transporting the relative spin structure on $\Lambda_0$ along \eqref{eq-lag-path}, we obtain a relative spin structure on $\Lambda_1$.
Then we compare it with the given relative spin structure on $\Lambda_1$.
Their difference is represented by a class $\delta \in H^1(C;\mathbf{Z}_2)$.
We denote by $\mathcal{L}$ the rank-one integral local system on $C$ determined by $\delta$ up to isomorphism.
We also write $\mathcal{L}_\mathbf{k} = \mathcal{L} \otimes_\mathbf{Z} \mathbf{k}$.

The following is a consequence of a Floer--Morse comparison result studied in \cite{poz94,sei99,sch16}.

\begin{prop}\label{prop-morse-floer}
	Let $Q$ be an oriented connected closed smooth manifold and $N \subset Q$ be a connected closed smooth submanifold.
	Fix brane structures on $Z_Q$ and $\nu^*N$.
	Then there is an isomorphism
	\begin{equation*}
		HW^j(Z_Q,\nu^*N;\mathbf{k}) \cong HM^{j-c}(N;\mathcal{L}_\mathbf{k})
	\end{equation*}
	for all $j \in \mathbf{Z}$ and some $c \in \mathbf{Z}$.
\end{prop}

\begin{rmk}
	When $\mathrm{char}\,\mathbf{k} = 2$, the rank-one local system $\mathcal{L}_\mathbf{k}$ becomes trivial.
	Thus we simply have
	\begin{equation*}
		HW^j(Z_Q,\nu^*N;\mathbf{k}) \cong HM^{j-c}(N;\mathbf{k})
	\end{equation*}
	for all $j \in \mathbf{Z}$ and some $c \in \mathbf{Z}$.
	In particular, we have $\dim HW^j(Z_Q,\nu^*N;\mathbf{k}) = b_{j-c}(N;\mathbf{Z}_2)$.
\end{rmk}

\begin{rmk}
	If $Q$ is simply-connected, a relative spin structure on $Z_Q$ exists uniquely.
	Therefore we only need to fix a relative spin structure on $\nu^*N$ in such a case.
	This corresponds to the case of Theorem \ref{thm-loop-splt} and Corollary \ref{cor-sph-splt}.
\end{rmk}

\begin{rmk}
	The rank-one integral local system $\mathcal{L}$ in Theorem \ref{thm-nul-splt} is defined similarly.
	However, in this case, we should also take into account the grading structures.
	More precisely, we transport the grading and relative Pin$^+$ structures on $\Lambda_0$ along \eqref{eq-lag-path}.
	Then we compare them with the given grading and relative Pin$^+$ structures on $\Lambda_1$.
	Comparing relative Pin$^+$ structures gives a class $\delta \in H^1(C;\mathbf{Z}_2)$ and comparing grading structures gives a number $c \in \mathbf{Z}_2$.
	We define $\mathcal{L}$ as the rank-one integral local system on $C$ determined by $\delta + c \cdot w_1(\Lambda_1) \in H^1(C;\mathbf{Z}_2)$ up to isomorphism.
	
	In this case, a relative Pin$^+$ structure on $Z_Q$ does not need to be unique in general.
	However, if $i : N \hookrightarrow Q$ is null-homotopic, the resulting rank-one integral local system $\mathcal{L}$ does not depend on the choice of a relative Pin$^+$-structure since the pullback $i^* : H^1(Q;\mathbf{Z}_2) \to H^1(N;\mathbf{Z}_2)$ vanishes.
	Therefore we only need to fix a relative Pin$^+$ structure on $\nu^*i(N)$ in Theorem \ref{thm-nul-splt}.
\end{rmk}

To complete the proof of Theorem \ref{thm-loop-splt}, we will also use the following standard lemma which relates the intersection degrees and the Morse indices.

\begin{lem}\label{lem-pert}
	Let $Q$ be an oriented connected closed smooth manifold and $N \subset Q$ be a connected closed smooth submanifold.
	Put $K = \nu^*N$.
	For any Morse function $f : N \to \mathbf{R}$, there is a compactly supported Hamiltonian perturbation $K_\varepsilon$ of $K$ which intersects with $Z_Q$ transversely at
	\begin{equation*}
		Z_Q \cap K_\varepsilon = \{(q,0) \,|\, q \in \mathrm{Crit}(f)\}.
	\end{equation*}
	Moreover, for the ordered pair $(Z_Q,K_\varepsilon)$ and the transported grading on $K_\varepsilon$, their degrees are
	\begin{equation*}
		|q| = \mathrm{ind}_f(q)+c
	\end{equation*}
	for some $c \in \mathbf{Z}$.
\end{lem}

\begin{proof}[Proof of Theorem \ref{thm-loop-splt}]
	First, note that $Q$ is orientable since it is simply-connected.
	By the assumption \eqref{eq-loop-gap} together with the fact that $HW^j(T^*_qQ,T^*_qQ;\mathbf{k}) \cong H_{-j}(\Omega_qQ;\mathbf{k})$ (see \cite[Theorem B]{abb-sch10}), we have
	\begin{equation*}
		\quad HW^j(T^*_qQ,T^*_qQ;\mathbf{k}) \cong H_{-j}(\Omega_qQ;\mathbf{k}) = 0 \quad (-m<j<0).
	\end{equation*}
	Therefore the assumption \eqref{eq-hw-van} of Theorem \ref{thm-gen-splt} is satisfied.
	It remains to show that $L = \nu^*N$ admits a compactly supported Hamiltonian perturbation transverse to $Z_Q$ whose intersection degrees lie in an interval of width at most $m$.
	This can be shown by applying Lemma \ref{lem-pert}.
	Since $N$ is of dimension $d \leq m$, we also see that the intersection degrees lie in an interval of width at most $m$.
	
	Consequently, there is a quasi-isomorphism
	\begin{equation}\label{eq-dir-sum}
		L \simeq \bigoplus_{j \in \mathbf{Z}} T^*_qQ[-j]^{\oplus \dim HW^j(Z_Q,L;\mathbf{k})}
	\end{equation}
	in $\mathrm{Tw}\,\mathcal{W}(T^*Q;\mathbf{k})$ by Theorem \ref{thm-gen-splt}.
	By Proposition \ref{prop-morse-floer}, we have
	\begin{equation}\label{eq-betti}
		\dim HW^j(Z_Q,L;\mathbf{k}) = \dim HM^{j-c}(N;\mathcal{L}_\mathbf{k}) = b_{j-c}(N;\mathcal{L}_\mathbf{k})
	\end{equation}
	for all $j \in \mathbf{Z}$ and some $c \in \mathbf{Z}$.
	We can assume that $c=0$ by shifting the grading structure on $L$ by $c$ if necessary.
	Inserting \eqref{eq-betti} into \eqref{eq-dir-sum}, we obtain the desired result.
\end{proof}

\subsection{Null-homotopy implies splitting}

The proof of Theorem \ref{thm-nul-splt} follows a strategy similar to that of Theorem \ref{thm-hom-inv}.
We will first upgrade a smooth null-homotopy to a smooth isotopy of smooth embeddings by introducing an additional coordinate.
Then, by lifting it to the cotangent bundle, we obtain a quasi-isomorphism in the stabilized wrapped Fukaya category.

\begin{lem}\label{lem-nul-iso}
	Let $Q,N^d$ be connected closed smooth manifolds and $i : N \hookrightarrow Q$ be a null-homotopic smooth embedding.
	Then there are $m \geq 2d+2$, a point $x \in S^m$, and a smooth embedding $j : N \hookrightarrow S^m$ such that
	\begin{equation*}
		\nu^*i(N) \times T^*_xS^m \simeq T^*_qQ \times \nu^*j(N)
	\end{equation*}
	in $\mathrm{Tw}\,\mathcal{W}(T^*Q \times T^*S^m;\mathbf{k})$ for suitably chosen grading and relative Pin$^+$ structures.
\end{lem}

\begin{proof}
	Choose a smooth null-homotopy $H_t : N \to Q$ with $H_0=i$ and $H_1 \equiv q$.
	Choose a smooth embedding $e : N \hookrightarrow \mathbf{R}^m$, for some $m \geq 2d+2$, scaled into a ball $0 \in B \subset \mathbf{R}^m$.
	Also choose a smooth embedding $f : B \hookrightarrow S^m$ with $f(0) = x$.
	Then we define
	\begin{equation*}
		I_t(y) = (H_t(y),f(te(y))).
	\end{equation*}
	For $t>0$, it is a smooth embedding since the second component is.
	At $t=0$, it is a smooth embedding since the first component is.
	Therefore it is a smooth isotopy of smooth embeddings whose end points are $i(N) \times \{x\}$ and $\{q\} \times j(N)$ where $j = f \circ e : N \hookrightarrow S^m$.
	Then, by Lemma \ref{lem-cot-lift}, its cotangent lift gives an exact Hamiltonian isotopy from $\nu^*i(N) \times T^*_xS^m$ to $T^*_qQ \times \nu^*j(N)$.
	By Remark \ref{rmk-ham-inv}, this shows that
	\begin{equation*}
		\nu^*i(N) \times T^*_xS^m \simeq T^*_qQ \times \nu^*j(N)
	\end{equation*}
	in $\mathrm{Tw}\,\mathcal{W}(T^*Q \times T^*S^m;\mathbf{k})$ for suitably chosen brane structures.
\end{proof}

\begin{proof}[Proof of Theorem \ref{thm-nul-splt}]
	Write $L = \nu^*i(N)$, $F = T^*_qQ$, $G = T^*_xS^m$, and $K = \nu^*j(N)$ as in Lemma \ref{lem-nul-iso}.
	Thus we have a quasi-isomorphism $L \times G \simeq F \times K$ or, equivalently,
	\begin{equation}\label{eq-nul-kun}
		\mathcal{K}(L,G) \simeq \mathcal{K}(F,K)
	\end{equation}
	in $\mathrm{Tw}\,\mathcal{W}(T^*Q \times T^*S^m;\mathbf{k})$ by transferring the given brane structure on $L \times G$ to that on $F \times K$.
	Since $d<m$, we can apply Corollary \ref{cor-sph-splt} to $K \subset T^*S^m$ and obtain a quasi-isomorphism
	\begin{equation*}
		K \simeq \bigoplus_{j=0}^d G[-j]^{\oplus b_j(N;\mathcal{L}_\mathbf{k})}
	\end{equation*}
	in $\mathrm{Tw}\,\mathcal{W}(T^*S^m;\mathbf{k})$ by shifting the grading structure on $K$ (and that on $L$ simultaneously) if necessary.
	Inserting this into \eqref{eq-nul-kun}, we obtain
	\begin{equation*}
		\mathcal{K}(L,G) \simeq \mathcal{K}\left(F,\bigoplus_{j=0}^d G[-j]^{\oplus b_j(N;\mathcal{L}_\mathbf{k})}\right) \simeq \mathcal{K}\left(\bigoplus_{j=0}^d F[-j]^{\oplus b_j(N;\mathcal{L}_\mathbf{k})},G\right).
	\end{equation*}
	By Corollary \ref{cor-cancel}, we conclude that
	\begin{equation*}
		L \simeq \bigoplus_{j=0}^d F[-j]^{\oplus b_j(N;\mathcal{L}_\mathbf{k})}
	\end{equation*}
	in $\mathrm{Tw}\,\mathcal{W}(T^*Q;\mathbf{k})$.
\end{proof}

\section{Examples}\label{sec6}

\subsection{Local knots in the 3-torus}

Choose a ball $B \subset T^3$ which is evenly covered with respect to the universal covering.
Let $i_0,i_1 : S^1 \hookrightarrow B \subset T^3$ be smooth embeddings whose images $K_0,K_1$ are an unknot and a trefoil knot respectively.

Write $L_j = \nu^*K_j \subset T^*T^3$ for $j=0,1$.
They are both diffeomorphic to $S^1 \times \mathbf{R}^2$.
Moreover both embeddings are null-homotopic and thus Theorem \ref{thm-hom-inv} gives
\begin{equation*}
	L_0 \simeq L_1
\end{equation*}
in $\mathcal{W}(T^*T^3)$ after matching brane structures.
However we will see that they are not cylindrical Lagrangian isotopic.

In order to prove it, we use the following theorem.

\begin{thm}[{\cite[Theorem 8]{she19}}]\label{thm-shende}
	Let $K_0,K_1 \subset \mathbf{R}^3$ be smooth links.
	If their unit conormal bundles are Legendrian isotopic, then we have
	\begin{equation*}
		\pi_1(\mathbf{R}^3 \setminus K_0) \cong \pi_1(\mathbf{R}^3 \setminus K_1).
	\end{equation*}
\end{thm}

\begin{prop}
	The conormal bundles $L_0,L_1 \subset T^*T^3$ are not cylindrical Lagrangian isotopic.
\end{prop}

\begin{proof}
	Equip $T^3$ with a Riemannian metric.
	Suppose there is an isotopy of cylindrical Lagrangian submanifolds from $L_0$ to $L_1$.
	Then it induces a Legendrian isotopy of the asymptotic boundaries $\Lambda_j = \partial_\infty L_j \subset S^*T^3$ where $S^*T^3$ denotes the unit cotangent bundle of $T^3$.
	The universal covering of $T^3$ induces a contact covering
	\begin{equation*}
		p : S^*\mathbf{R}^3 \to S^*T^3.
	\end{equation*}
	Let us show that the Legendrian isotopy in $S^*T^3$ can be lifted to that in $S^*\mathbf{R}^3$.
	
	Let us parameterize the Legendrian isotopy by $I_t : T^2 \hookrightarrow S^*T^3$ so that the image of $I_j$ is $\Lambda_j$ for $j=0,1$.
	Choose a lift $\tilde{I}_0 : T^2 \hookrightarrow S^*\mathbf{R}^3$ of $I_0$ whose image is the unit conormal bundle of a lift $\tilde{K}_0 \subset \mathbf{R}^3$ of $K_0$.
	Then we obtain a smooth lift $\tilde{I}_t : T^2 \hookrightarrow S^*\mathbf{R}^3$ of the entire isotopy starting from the chosen lift $\tilde{I}_0$.
	Since $p$ is a local contactomorphism, it is also a Legendrian isotopy.
	Also note that the image of $\tilde{I}_1$ is the unit conormal bundle of a lift $\tilde{K}_1 \subset \mathbf{R}^3$ of $K_1$.
	
	Therefore $\tilde{I}_t$ gives a Legendrian isotopy between the unit conormal bundles of an unknot $\tilde{K}_0$ and a trefoil knot $\tilde{K}_1$.
	By Theorem \ref{thm-shende}, this is impossible since
	\begin{equation*}
		\pi_1(\mathbf{R}^3 \setminus \tilde{K}_0) \cong \mathbf{Z},\quad \pi_1(\mathbf{R}^3 \setminus \tilde{K}_1) \cong \langle a,b \,|\, a^2=b^3 \rangle.
	\end{equation*}
	Consequently, there cannot be a cylindrical Lagrangian isotopy between $L_0$ and $L_1$.
\end{proof}

\begin{rmk}
	The same proof shows that the conormal bundles $\nu^*K_0,\nu^*K_1 \subset T^*T^3$ of local knots $K_0,K_1 \subset T^3$ are not cylindrical Lagrangian isotopic if the knot groups of $K_0,K_1$ are not isomorphic.
\end{rmk}

Let $L \in \mathcal{W}(T^*T^3)$ be the object determined by either conormal bundle up to quasi-isomorphism.
Since it is the conormal bundle of a null-homotopic submanifold, it splits into shifted copies of a cotangent fiber $F=T^*_xT^3$ by Theorem \ref{thm-nul-splt}.
Let us see how the splitting depends on the choice of a spin structure on $L$.

First note that there are exactly two spin structures on $L$ up to isomorphism since $H^1(L;\mathbf{Z}_2) \cong H^1(S^1;\mathbf{Z}_2) \cong \mathbf{Z}_2$.
Choose a generator $a$ of $\pi_1(S^1) \cong \mathbf{Z}$.
For $u=\pm 1$, let $\mathfrak{s}_u$ be the spin structure on $L$ such that the corresponding rank-one integral local system $\mathcal{L}_u$ has monodromy $u$ along $a$.

The cellular cochain complex of $S^1$ with coefficients in $\mathcal{L}_{u,\mathbf{k}}$ is
\begin{equation*}
	C^*(S^1;\mathcal{L}_{u,\mathbf{k}}) = \left[\mathbf{k} \overset{u-1}{\longrightarrow} \mathbf{k}\right]
\end{equation*}
with terms in degrees zero and one.
Thus, if $\mathrm{char}\,\mathbf{k} \neq 2$, we have
\begin{equation*}
	b_0(S^1;\mathcal{L}_{u,\mathbf{k}}) =
	\begin{cases}
		1 & (u=+),\\
		0 & (u=-),
	\end{cases}\quad
	b_1(S^1;\mathcal{L}_{u,\mathbf{k}}) =
	\begin{cases}
		1 & (u=+),\\
		0 & (u=-).
	\end{cases}
\end{equation*}
Theorem \ref{thm-nul-splt} therefore gives a quasi-isomorphism
\begin{equation*}
	(L,\mathfrak{s}_u) \simeq \bigoplus_{j=0}^1 F[-j]^{\oplus b_j(S^1;\mathcal{L}_{u,\mathbf{k}})} =
	\begin{cases}
		F \oplus F[-1] & (u=+),\\
		0 & (u=-).
	\end{cases}
\end{equation*}
in $\mathrm{Tw}\,\mathcal{W}(T^*T^3;\mathbf{k})$ by shifting the grading structure on $L$ if necessary.
On the other hand, if $\mathrm{char}\,\mathbf{k}=2$, we always have
\begin{equation*}
	L \simeq \bigoplus_{j=0}^1 F[-j]^{\oplus b_j(S^1;\mathbf{Z}_2)} = F \oplus F[-1].
\end{equation*}

\subsection{Klein bottles in the 4-sphere}

Let $K = \mathbf{RP}^2 \# \mathbf{RP}^2$ be the Klein bottle.
As described in \cite[Example 2.3]{cop23}, there are two smooth embeddings $P_\pm \subset S^4$ of $\mathbf{RP}^2$ with normal Euler numbers $e(P_\pm)=\pm 2$.
By taking the connected sums, we obtain smooth embeddings $i_0,i_1 : K \hookrightarrow S^4 \# S^4 \simeq S^4$ whose images are
\begin{equation*}
	K_0 = i_0(K) = P_+ \# P_-,\quad K_1 = i_1(K) = P_+ \# P_+.
\end{equation*}
Since the normal Euler number is additive under connected sum, their normal Euler numbers are
\begin{equation}\label{eq-euler}
	e(K_0)=0,\quad e(K_1)=4.
\end{equation}

Write $L_j = \nu^*K_j \subset T^*S^4$ for $j=0,1$.
Both embeddings are null-homotopic and thus Theorem \ref{thm-hom-inv} gives
\begin{equation*}
	L_0 \simeq L_1
\end{equation*}
in $\mathcal{W}(T^*S^4)$ after matching brane structures.
However we will see that they are not diffeomorphic and thus not cylindrical Lagrangian isotopic.

The fundamental group of the Klein bottle $K$ is
\begin{equation*}
	G = \pi_1(K) \cong \langle a,b \,|\, aba^{-1}=b^{-1} \rangle.
\end{equation*}
The subgroup $H = \langle a^2,b \rangle \cong \mathbf{Z}^2$ is a characteristic subgroup of $G$, i.e., it is invariant under any automorphism of $G$.
Indeed, it is the unique abelian subgroup of index two.
Now consider the corresponding double covering
\begin{equation*}
	p : \mathbf{R}^2/H \simeq T^2 \to K.
\end{equation*}
Since $p$ is a local diffeomorphism and $H$ is a characteristic subgroup, the lifting property shows the following.

\begin{lem}\label{lem-cov-lift}
	Let $E_0,E_1 \to K$ be vector bundles over the Klein bottle $K$.
	Then every diffeomorphism $f : E_0 \to E_1$ lifts to a diffeomorphism $\tilde{f} : p^*E_0 \to p^*E_1$.
\end{lem}

\begin{prop}
	The conormal bundles $L_0,L_1 \subset T^*S^4$ are not diffeomorphic.
	In particular, they are not cylindrical Lagrangian isotopic.
\end{prop}

\begin{proof}
	Equip $S^4$ with a Riemannian metric.
	It enables us to identify the conormal bundles $L_j = \nu^*K_j \subset T^*S^4$ with the normal bundles $E_j \subset TS^4$ of $K_j$ for $j=0,1$.
	Suppose there is a diffeomorphism $f : E_0 \to E_1$.
	Then it lifts to a diffeomorphism $\tilde{f} : p^*E_0 \to p^*E_1$ by Lemma \ref{lem-cov-lift}.
	
	Let $T_j \subset p^*E_j$ be the zero sections for $j=0,1$.
	Since each $p^*E_j$ deformation retracts onto $T_j \simeq T^2$, we have $H_2(p^*E_j;\mathbf{Z}) = \mathbf{Z}[T_j]$.
	Moreover, since $\tilde{f} : p^*E_0 \to p^*E_1$ is a diffeomorphism, it follows that $\tilde{f}_*[T_0] = \pm [T_1]$ and the invariance of the intersection pairing up to sign implies that
	\begin{equation}\label{eq-int}
		[T_0]^2 = \pm [T_1]^2.
	\end{equation}
	
	For each $j=0,1$, choose a transverse section $s_j : K_j \to E_j$ and let $\tilde{s}_j = p^*s_j : T_j \to p^*E_j$.
	For a sufficiently small $\varepsilon>0$, the graph of $\varepsilon \tilde{s}_j$ and $T_j$ represent the same homology class.
	Moreover their intersection points are exactly the zeroes of $\tilde{s}_j$ and their signs agree.
	Thus $[T_j]^2$ coincides with the signed count of the zeroes of $\tilde{s}_j$.
	
	On the other hand, the double covering $p$ induces a two-to-one correspondence between the zeroes of $\tilde{s}_j$ and those of $s_j$ such that the corresponding zeroes have the same signs.
	Since the signed count of the zeroes of $s_j$ is precisely the normal Euler number of $K_j$, it follows that
	\begin{equation*}
		[T_0]^2=2e(K_0)=0,\quad [T_1]^2=2e(K_1)=8
	\end{equation*}
	by \eqref{eq-euler}.
	This contradicts \eqref{eq-int}.
	Consequently, there cannot be a diffeomorphism between $E_0 \simeq L_0$ and $E_1 \simeq L_1$.
\end{proof}

Let $L \in \mathcal{W}(T^*S^4)$ be the object determined by either conormal bundle up to quasi-isomorphism.
Since it is the conormal bundle of a null-homotopic submanifold, it splits into shifted copies of a cotangent fiber $F=T^*_xS^4$ by Theorem \ref{thm-nul-splt} (or Corollary \ref{cor-sph-splt}).
Let us see how the splitting depends on the choice of a spin structure on $L$.

First note that there are exactly four spin structures on $L$ up to isomorphism since $H^1(L;\mathbf{Z}_2) \cong H^1(K;\mathbf{Z}_2) \cong \mathbf{Z}_2 \oplus \mathbf{Z}_2$.
Let us again use the presentation $\pi_1(K) \cong \langle a,b \,|\, aba^{-1}=b^{-1} \rangle$.
For $u,v=\pm 1$, let $\mathfrak{s}_{uv}$ be the spin structure on $L$ such that the corresponding rank-one integral local system $\mathcal{L}_{uv}$ has monodromy $u$ along $a$ and $v$ along $b$.

The cellular cochain complex of $K$ with coefficients in $\mathcal{L}_{uv,\mathbf{k}}$ is
\begin{equation*}
	C^*(K;\mathcal{L}_{uv,\mathbf{k}}) = \left[\mathbf{k} \overset{d_0}{\longrightarrow} \mathbf{k} \oplus \mathbf{k} \overset{d_1}{\longrightarrow} \mathbf{k}\right]
\end{equation*}
with terms in degrees zero, one, and two.
Here the differential is given by
\begin{equation*}
	d_0 =
	\begin{pmatrix}
		u-1\\
		v-1
	\end{pmatrix},\quad
	d_1 =
	\begin{pmatrix}
		1-v & u+v
	\end{pmatrix}.
\end{equation*}
Thus, if $\mathrm{char}\,\mathbf{k} \neq 2$, we have
\begin{equation*}
	b_0(K;\mathcal{L}_{uv,\mathbf{k}}) =
	\begin{cases}
		1 & (uv=++),\\
		0 & (uv=-+),\\
		0 & (uv=+- \text{ or } --),
	\end{cases}\quad
	b_1(K;\mathcal{L}_{uv,\mathbf{k}}) =
	\begin{cases}
		1 & (uv=++),\\
		1 & (uv=-+),\\
		0 & (uv=+- \text{ or } --),
	\end{cases}
\end{equation*}
\begin{equation*}
	b_2(K;\mathcal{L}_{uv,\mathbf{k}}) =
	\begin{cases}
		0 & (uv=++),\\
		1 & (uv=-+),\\
		0 & (uv=+- \text{ or } --).
	\end{cases}
\end{equation*}
Theorem \ref{thm-nul-splt} (or Corollary \ref{cor-sph-splt}) therefore gives a quasi-isomorphism
\begin{equation*}
	(L,\mathfrak{s}_{uv}) \simeq \bigoplus_{j=0}^2 F[-j]^{\oplus b_j(K;\mathcal{L}_{uv,\mathbf{k}})} =
	\begin{cases}
		F \oplus F[-1] & (uv=++),\\
		F[-1] \oplus F[-2] & (uv=-+),\\
		0 & (uv=+- \text{ or } --)
	\end{cases}
\end{equation*}
in $\mathrm{Tw}\,\mathcal{W}(T^*S^4;\mathbf{k})$ by shifting the grading structure on $L$ if necessary.
On the other hand, if $\mathrm{char}\,\mathbf{k}=2$, we always have
\begin{equation*}
	L \simeq \bigoplus_{j=0}^2 F[-j]^{\oplus b_j(K;\mathbf{Z}_2)} = F \oplus F[-1]^{\oplus 2} \oplus F[-2].
\end{equation*}

\bibliographystyle{amsplain}
\bibliography{Bibliography}

\end{document}